\documentclass[11pt]{amsart}

\usepackage{enumitem, amsmath, amsthm, amsfonts, amssymb, xy,  mathrsfs, graphicx, lscape}
\usepackage[usenames, dvipsnames]{color}
\usepackage[margin=1in]{geometry} 
\usepackage{tikz}
\usepackage{pgfplots}
\usepackage{mathtools}
\usepackage{comment}
\usetikzlibrary{matrix,arrows, calc}
\pgfplotsset{compat=1.17}
\usepackage{tikz-cd}
\usepackage{xcolor}
\usepackage{stackengine}

\theoremstyle{definition}

\numberwithin{equation}{section}
\newtheorem{theorem}[equation]{Theorem}

\newtheorem{proposition}[equation]{Proposition}
\newtheorem{lemma}[equation]{Lemma}
\newtheorem{corollary}[equation]{Corollary}
\newtheorem{conjecture}[equation]{Conjecture}

\newtheorem{rmk}[equation]{Remark}
\newenvironment{remark}[1][]{\begin{rmk}[#1] }{\popQED \end{rmk}}
\newtheorem{eg}[equation]{Example}

\newtheorem{defn}[equation]{Definition}
\newenvironment{definition}[1][]{\begin{defn}[#1]}{\popQED \end{defn}}
\newtheorem{ques}[equation]{Question}

\usepackage[in]{fullpage}
\usepackage[colorlinks=true, pdfstartview=FitV, linkcolor=black, citecolor=black, urlcolor=black]{hyperref}

\renewcommand{\phi}{\varphi}
\renewcommand{\emptyset}{\varnothing}

\makeatletter
\def\Ddots{\mathinner{\mkern1mu\raise\p@
\vbox{\kern7\p@\hbox{.}}\mkern2mu
\raise4\p@\hbox{.}\mkern2mu\raise7\p@\hbox{.}\mkern1mu}}
\makeatother

\usepackage[utf8]{inputenc}

\title{Moduli of Representations of Strongly Simply Connected Algebras of Polynomial Growth}

\begin{document}
\author{Cody Gilbert}
\address{Saint Louis University, Department of Mathematics and Statistics, Saint Louis, USA}
\email[Cody Gilbert]{cody.gilbert@slu.edu}

\maketitle

\begin{abstract}
We prove irreducible components of moduli spaces of semistable representations of strongly simply connected algebras of polynomial growth are isomorphic to products of projective spaces. Using the multicoil structure, we show that every strongly connected component of the Ext-quiver of a finite semibrick containing an oriented cycle is itself a simple directed cycle. We then employ \'etale slices and one-parameter subgroups to reduce the computation of the completed local rings of the moduli scheme to the invariant theory of directed cycles, establishing smoothness. The main theorem extends the analogous product-of-projective-spaces phenomenon for special biserial and tame tilted algebras.
\end{abstract}

\tableofcontents

\section{Introduction}
Throughout this paper, $k$ will be an algebraically closed field of characteristic zero, all quivers will be finite and connected and all algebras will be assumed to be associative and finite-dimensional over $k$.

In this paper, we view representations of algebras through the lens of Geometric Invariant Theory (GIT) in order to construct moduli spaces of representations, which were introduced by King in \cite{KING}. These moduli spaces of representations are projective varieties whose points are in bijection with isomorphism classes of polystable representations. Work dedicated to understanding moduli of representations of algebras includes \cite{BobSkow, DoLe, GeissSchroer,Reineke2, Reineke3, Domokos, Reineke1, tametilted, Weist, FlorLaw, quasitilted, ChiCar, gentle, ReiSch, ModDec, Hoskins1, Hoskins2, ModSpBi, HosSchaf, AmruDubey, Franzen, ChiKli, FrReiSaba}. 

In general, moduli of representations can be arbitrarily complicated, in the sense that any projective variety is expressible as a moduli space of representations \cite{Hille, Huisgen}. With this in mind, we impose conditions on the algebras of consideration in order to obtain more precise descriptions of their moduli spaces. For example, from the above observation, there is no hope in classifying moduli spaces of representations of wild algebras; however, when restricting our focus to tame algebras there is still hope that the following classification will hold:

\begin{conjecture}\cite[\S 7]{gentle}\label{conj:conjecture}
Let $(Q, I)$ be a bound quiver, and $A=kQ/I$ its bound quiver algebra. If $A$ is of tame representation type, then for any irreducible component $Z\subset \text{rep}_Q(I, \textbf{d})$ and any weight $\theta$ such that $Z^{ss}_{\theta}\neq \emptyset$, $\mathcal{M}(Z)^{ss}_{\theta}$ is a product of projective spaces.
\end{conjecture}
Due to the lack of classification of tame algebras, this conjecture is unlikely to be proven
in the near future, so it makes sense to restict our focus to specific types of tame
algebras. In fact, for certain classes of tame algebras, the above decomposition of moduli
spaces as a product of projective spaces is known to hold. For instance, the
decomposition holds for hereditary algebras \cite{chindrisHereditary}, tame tilted algebras \cite[Proposition 4.4]{tametilted}, tame
quasi-tilted algebras \cite[Proposition 6.2]{quasitilted}, gentle algebras
\cite[Theorem 1]{gentle} and special biserial algebras \cite[Theorem 1.1]{ModSpBi}.

In this paper, we consider strongly simply connected algebras of polynomial growth. Recall that a triangular algebra $A$ is said to be strongly simply connected if every full connected convex subcategory of $A$ is simply connected. In other words, every bound quiver presentation of such a subcategory has trivial fundamental group. For path algebras, this condition amounts to requiring that the underlying graph of the quiver be a tree \cite[Section 2]{Skow97}. 

Even in the hereditary case, such an algebra may admit infinitely many pairwise nonisomorphic indecomposable modules of the same dimension. If $A$ has polynomial growth, there is a polynomial $p$ such that, in each dimension $d$, at most $p(d)$ one-parameter families suffice to parametrize all but finitely many isomorphism classes of indecomposable $A$-modules. Skowroński showed that a strongly simply connected algebra has polynomial growth if and only if it is a multicoil algebra \cite[Theorem 4.1]{Skow97}. Of particular importance to us is that the modules lying on any given cycle of nonzero nonisomorphisms in \(\operatorname{ind} A\) belong to a common standard coil.

To see how one-parameter families enter into the study of Conjecture 1.1, suppose that $\{S_\lambda\}_{\lambda\in U}$ is a family of pairwise nonisomorphic $\theta$-stable modules of the same dimension vector, where $U$ is a nonempty open subset of $\mathbb{P}^1$. By the Krull–Schmidt theorem, the isomorphism classes of the $\theta$-polystable modules $$S_{\lambda_1}\oplus\cdots\oplus S_{\lambda_m}$$ are in bijection with unordered $m$-tuples of points of $U$, with repetitions allowed. Since $\text{Sym}^m(\mathbb{P}^1)\cong\mathbb{P}^m$, this suggests how projective spaces arise as factors of the moduli space. The difficulty is to understand what happens at the boundary of such families, where a stable module may specialize to a strictly semistable one. We obtain the following result.

\begin{theorem}\label{thm:coilmod}
Let $A$ be a strongly simply connected multicoiled algebra. Then any irreducible component of a moduli space $\mathcal{M}(A, \textbf{d})^{ss}_{\theta}$ is isomorphic to a product of projective spaces.
\end{theorem}

\begin{corollary}\label{cor:pgtssc}
    Let $A$ be a Tame strongly simply connected algebra of polynomial growth. Then any irreducible component of a moduli space $\mathcal{M}(A, \textbf{d})^{ss}_{\theta}$ is isomorphic to a product of projective spaces.
\end{corollary}

The main step in the proof of Theorem \ref{thm:coilmod} is to show that, for a strongly simply connected multicoil algebra $A$, the entire moduli scheme is smooth for every dimension vector $\mathbf{d}$ and weight $\theta$. By a result of de la Peña and Skowroński \cite[Theorem B]{PenaSkow96}, we have $\text{Ext}_A^r(X,X)=0$ for every indecomposable $A$-module $X$ and every $r\geq 2$. This vanishing can fail for a \(\theta\)-polystable module. In Section 3, we prove that $$\text{Ext}_A^r(X,Y)=0$$ for $r\geq 2$ whenever $X$ and $Y$ lie on a common cycle in $\text{ind} A$. We then show that in the Ext-quiver of any finite semibrick, each strongly connected component containing an oriented cycle is itself a simple directed cycle.

In Section 4, we use a one-parameter subgroup of the automorphism group of a polystable module to show that only these cyclic components contribute to the completed local ring of the moduli scheme. More precisely, if $M=\bigoplus_{i=1}^t S_i^{\oplus m_i}$ is $\theta$-polystable with pairwise nonisomorphic $\theta$-stable factors $S_i$, then the completed local ring at $[M]$ is a formal power series ring over $k$. Each cyclic strongly connected component $\Sigma$ of the Ext-quiver of $\{S_1,\ldots,S_t\}$ contributes precisely $\min_{i\in\Sigma}m_i$ variables. In particular, each irreducible component of the moduli space is normal. Theorem 1.2 then follows from the decomposition theorem of Chindris and Kinser \cite[Theorem 1]{ModDec} and the description of stable moduli spaces for tame algebras due to Carroll and Chindris \cite[Proposition 12]{ChiCar}.

\section{Moduli of Representations of Algebras}
\subsection{Representation Varieties}
A classical
result from Gabriel gives that any finite dimensional unital, associative $k$-algebra $A$ is Morita equivalent to a quotient $kQ/I$,
where $Q$ is a finite quiver uniquely determined by $A$ and $I$ is an admissible ideal of the path algebra $kQ$ generated by a collection $\mathcal{R}$ of linear combinations of paths of length at least two.
With this in mind, and by slight abuse of terminology, we refer to a module over $kQ$ annihilated by $I$ as a module over $A$. 
The explicit construction of $Q$ and $I$, given an algebra $A$, can be found in \cite[\S 2.3]{ASS06}.

For a quiver $Q$, we will let $Q_0$ denote the set of vertices and $Q_1$ be the set of arrows.
Further, $ta$ and $ha$ will denote the tail and head of an arrow $ta \xrightarrow{a} ha$, respectively.
We will assume throughout that $Q$ has finitely many arrows and vertices. 
For a fixed dimension vector $\textbf{d}\in\mathbb{N}^{Q_0}$, we define the affine representation variety $\text{rep}_Q(I,\textbf{d})$,
which parametrizes the $\textbf{d}$-dimensional representations of $A\cong kQ/I$ along with a fixed basis. 
Explicitly, 

\begin{equation*}\label{eqn:RepVar}
\text{rep}_Q(I,\textbf{d}):=\{M\in \prod_{a\in Q_1}\text{Mat}_{\textbf{d}(ha)\times \textbf{d}(ta)}(k)\,|\, M(r)=0, \text{ for all } r\in I\}.
\end{equation*}
In general, $\text{rep}_Q(I,\textbf{d})$ does not need to be irreducible. 

With $\text{GL}(\textbf{d})=\prod_{x\in Q_0} \text{GL}(\textbf{d}(x), k)$, we have an action on $\text{rep}_Q(I,\textbf{d})$ defined by 
\begin{equation}
    (\phi\cdot M)(a):=\phi(ha)M(a)\phi^{-1}(ta), \text{ where } a\in Q_1 \text{ and } \phi\in \text{GL}(\textbf{d}).
\end{equation}
One finds the orbits are in bijection with the isomorphism classes of $\textbf{d}$-dimensional representations over $A$. Additionally, the orbit-stabilizer theorem gives the equation
\begin{equation}\label{eqn:orbitstab}
    \dim \text{GL}(\textbf{d})\cdot M=\dim \text{GL}(\textbf{d})-\dim \text{Stab}_{\text{GL}(\textbf{d})}(M)=\dim\text{GL}(\textbf{d})-\dim\text{End}(M).
\end{equation}

An irreducible component $Z$ of $\text{rep}_Q(\langle \mathcal{R}\rangle,\textbf{d})$ is said to be indecomposable if its general points are indecomposable representations over $A$.
Similarly, $Z$ is a Schur component if the general points of $Z$ are Schur representations.
By definition, Schur components are indecomposable. 

For dimension vectors $\textbf{d}_i\in\mathbb{N}^{Q_0}$, and $\text{GL}(\textbf{d}_i)$-invariant constructible subsets $Z_i\subset \text{rep}_Q(I, \textbf{d}_i)$, $1\leq i\leq l$, we write 
\begin{equation*}
    Z_1 \oplus \ldots \oplus Z_l = \{M\in\text{rep}_Q(I, \sum_{i=1}^l\textbf{d}_i)\, |\, M\cong\bigoplus_{i=1}^l M_i \text{ with } M_i\in Z_i, \text{ for all } 1\leq i\leq l\} .
\end{equation*}
A result from de la Pe\~{n}a in \cite{dlP91} and Crawley-Boevey and Schro{\"e}r in \cite[Theorem 1.1]{CBS02} allows one to express any irreducible component $Z\subseteq\text{rep}_Q(I, \textbf{d})$ as a direct sum

\begin{equation}\label{eqn:irreducibledecomp}
    Z = \overline{Z_1\oplus\ldots\oplus Z_l}
\end{equation}
where the $Z_i\subseteq\text{rep}_Q(I, \textbf{d}_i)$ are indecomposable irreducible components with $\sum_{i=1}^l \textbf{d}_i=\textbf{d}$. Moreover, the $Z_1,\ldots, Z_l$ are uniquely determined by this decomposition, up to reordering.

When determining geometric properties of a representation variety over a finite dimensional algebra
$A=kQ/I$, it can be helpful to decompose the algebra into its $\rho$-block components
\cite{GLS}. Specifically, if $I$ is generated by a set $\{\rho_1,\ldots, \rho_m\}$ of
relations with $$\rho_k=\sum_{i=1}^s \lambda_i p_i,$$ and $Q(\rho_k)$ is the smallest
subquiver of $Q$ containing the paths $p_i$, then for arrows $a,b\in Q_1$, we write
$a\sim b$ if there is a $k\in \{1,\ldots m\}$ with $a,b\in Q(\rho_k)$.   

Each equivalence class with respect to $\sim$ in $Q$ determines a subquiver of $Q$ as
well as a subalgebra of $A$. These subalgebras are called the $\rho$-blocks of $A$. 

Let $A_1=kQ_1/I_1,\ldots, A_t=kQ_t/I_t$ be the $\rho$-blocks of $A$, $\textbf{d}\in \mathbb{N}^{|Q_0|}$ be a dimension vector, and for $1\leq j\leq t$, let $\pi_j(\textbf{d})$ be the corresponding dimension vector for $A_j$. Then each $M\in\text{rep}_Q(I,\textbf{d})$ induces an element $\pi_j(M)\in \text{rep}_{Q_j}(I_j, \textbf{d}_j)$ via restriction and we have the following isomorphism of affine varieties
\begin{align}\label{eqn: rho-block}
\text{rep}_Q(I, \textbf{d})&\rightarrow \text{rep}_{Q_1}(I_1, \pi_1(\textbf{d}))\times\ldots\times \text{rep}_{Q_t}(I_t, \pi_t(\textbf{d}))\\
M &\mapsto (\pi_1(M),\ldots, \pi_t(M)).\nonumber
\end{align}
The above isomorphism allows us to work with the simpler varieties
$\text{rep}_{Q_j}(I_j, \pi_j(\textbf{d}))$ 
in order to prove geometric properties of $\text{rep}_Q(I, \textbf{d})$.
For example, later in this paper we will prove irreducible components of varieties of skewed-gentle algebras are normal by showing the irreducible components of varieties over each $\rho$-block are normal.

The vanishing of $\text{Ext}_B^2(X,X)$ is of crucial importance to the establishment of the main theorem due to the following observation, which has appeared in a number of papers and is generally attributed to Voigt.

\begin{proposition}\cite{Voigt, PenaSkow96, GLS}\label{prop:smoothness}
    Let $X\in \text{rep}_B(\textbf{d})$ be a module with $$\text{Ext}^2_B(X,X)=0.$$ Then $\text{rep}_B(\textbf{d})$ is smooth at $X$.
\end{proposition}

\begin{definition}
    For a finite-dimensional $k$ algebra $A$, a semibrick is a collection $$\mathcal{S}=\{S_1, \ldots, S_t\}$$ of bricks such that $$\text{Hom}(S_i, S_j)=0\qquad (i\neq j).$$ Its Ext-quiver $Q_{\mathcal{S}}$ has vertices $S_1,S_2, \ldots, S_t$ with $$\#\{\text{arrows} \,S_i\rightarrow S_j\}=\dim_k \text{Ext}^1_A(S_i, S_j)$$
\end{definition}

\subsection{Semi-invariants}

The moduli spaces of interest will have coordinate rings given by semi-invariant rings, so we review spaces of semi-invariants briefly. 

The one-dimensional rational characters of $\text{GL}(n)$ are precisely the integer powers of determinants, so the characters of $\text{GL}(\textbf{d})$ are all of the form 

\begin{align*}
    \chi_{\theta}: \text{GL}(\textbf{d})& \rightarrow k^*\\
    (g_x)_{x\in Q_0}&\mapsto \prod_{x\in Q_0} \det (g_x)^{\theta(x)}
\end{align*}
where $\theta\in\mathbb{Z}^{Q_0}$ is an integral weight of $Q$. In this way, we get a natural isomorphism of $\mathbb{Z}^{Q_0}$ onto the group of rational characters of $\text{GL}(\textbf{d})$.   

For each rational character $\chi_{\theta}: \text{GL}(\textbf{d})\rightarrow k^{*}$ determined by a weight $\theta$, the eigenspace 
\begin{equation*}\label{eqn:SemiSpace}
\text{SI}(A,\textbf{d})_{\theta}=\{f \in k[\text{rep}_Q(I,\textbf{d})]\, | \, g\cdot f=\chi_{\theta}(g)f \text{ for all } g\in\text{GL}(\textbf{d})\}
\end{equation*}
is called the space of semi-invariants on $\text{rep}_Q(I,\textbf{d})$ of weight $\theta$.
If $\text{SI}(A,\textbf{d})_{\theta}\neq\{0\}$, then every 
$f\in \text{SI}(A,\textbf{d})_{\theta}\backslash\{0\}$ is a simultaneous eigenvector with eigenvalue $\chi_{\theta}(g)$ for all $g\in \text{GL}(\textbf{d})$. 
From these spaces we obtain the graded ring 
\begin{equation*}\label{eqn:SemiRing}
\bigoplus_{n\geq 0} \text{SI}(A,\textbf{d})_{n\theta}=k[\text{rep}_Q(I,\textbf{d})]^{\ker \chi_\theta}.
\end{equation*}
For $Z$ a $\text{GL}(\textbf{d})$-invariant, irreducible, closed subvariety of $\text{rep}_Q(I,\textbf{d})$, we can similarly define vector spaces $\text{SI}(Z)_{\theta}$ and hence obtain analogous graded rings for $Z$ as well. 

\subsection{Moduli Spaces of Representations}

The final ingredient required to define moduli spaces of representations involves introducing a notion of stability for affine representation varieties.
For this, we follow King's notion of stability found in \cite{KING}. 
With $\theta\in\mathbb{Z}^{Q_0}$ a weight and a dimension vector $\textbf{d}$, we define 
\begin{equation*}\label{eqn:DotProd}
\theta(\textbf{d})=\sum_{x\in Q_0}\theta(x)\textbf{d}(x).
\end{equation*}
\begin{definition}\label{def:Stability} {\ }

\begin{itemize}
\item A point $M\in\text{rep}_Q(I,\textbf{d})$ is $\theta$-semistable if $\theta(\text{\textbf{dim} } M)=0$ and $\theta(\text{\textbf{dim} } M')\leq 0$ for all $M'\leq M$.
\item A $\theta$-semistable representation $M$ is $\theta$-stable if $\theta(\text{\textbf{dim} } M')<0$ for all proper subrepresentations $M'$ of $M$.
\item A representation $M$ is $\theta$-polystable if it is a direct sum of $\theta$-stable representations.
\end{itemize}
\end{definition}

With the above definition in mind, we have two open (possibly empty) subsets
\begin{align*}
\text{rep}_Q(I, \textbf{d})^{ss}_{\theta}& =\{M\in \text{rep}_Q(I, \textbf{d})\, | \, M \text{ is } \theta\text{-semistable}\}\\
\text{rep}_Q(I,\textbf{d})^{s}_{\theta}& =\{M\in \text{rep}_Q(I, \textbf{d})\, | \, M \text{ is } \theta\text{-stable}\}
\end{align*}
of $\theta$(-semi)-stable representations of $A$ with dimension vector $\textbf{d}$.
The category $\text{rep}_Q(I)^{ss}_{\theta}$ of $\theta$-semistable representations of $A$ is abelian with simple objects precisely the $\theta$-stable representations.
In particular, Hom-spaces between $\theta$-stable representations either have dimension zero or one.
Further, two $\theta$-stable representations are $S$-equivalent if they have the same $\theta$-stable composition factors (counted with multiplicity).

In \cite{KING}, the projective spectrum is applied to the semi-invariant rings above to obtain the projective variety 
\begin{equation}\label{eqn:ModSpace}
\mathcal{M}(A, \textbf{d})^{ss}_{\theta}:= \text{Proj}(\bigoplus_{n\geq 0} \text{SI}(A,\textbf{d})_{n\theta}).
\end{equation}
The projective variety 
$\mathcal{M}(A, \textbf{d})^{ss}_{\theta}$
is a GIT quotient of 
$\text{rep}_Q(I, \textbf{d})^{ss}_{\theta}$
by the action of 
$\text{PGL}(\textbf{d})\leq \text{GL}(\textbf{d})$.
For $Z$ a $\text{GL}(\textbf{d})$-invariant, irreducible, closed subvariety of
$\text{rep}_Q(I, \textbf{d})$, we can define the locus of $\theta$(-semi)-stable representations 
$Z^{(s)s}_{\theta}$, as well as $\mathcal{M}(Z)^{(s)s}_{\theta}$, in an analogous manner.

By construction, the points of 
$\mathcal{M}(Z)^{ss}_{\theta}$ are in bijection with the closed, $\theta$-semistable $\text{GL}(\textbf{d})$-orbits in $Z$,
which are equivalent to the isomorphism classes of $\theta$-polystable representations in $Z^{ss}_{\theta}$.
In this sense, $\mathcal{M}(Z)^{ss}_{\theta}$ is a coarse moduli space for $\theta$-semistable representations of dimension vector $\textbf{d}$ up to $S$-equivalence.

In order to better understand $\mathcal{M}(Z)^{ss}_{\theta}$,
we would like to be able to relate the moduli space of $Z$ with the moduli spaces of its $\theta$-stable composition factors.
With this in mind, we begin with the following definition from \cite{ModDec}.

\begin{definition}\label{def:StableDecomp}
Let $Z$ be a $\text{GL}(\textbf{d})$-invariant, irreducible, closed subvariety of $\text{rep}_Q(I, \textbf{d})$, and assume $Z$ is $\theta$-semistable.
Consider a collection, $(Z_i\subseteq \text{rep}_Q(I,\textbf{d}_i))_i$ of $\theta$-stable irreducible components such that $Z_i\neq Z_j$ for $i\neq j$, along with a collection of multiplicities $(m_i\in \mathbb{Z}_{>0})_i$.
We say that $(Z_i, m_i)_i$ is a $\theta$-stable decomposition of $Z$ if, for a general representation $M\in Z^{ss}_{\theta}$, its corresponding $\theta$-polystable representation $\widetilde{M}$ is in $Z_1^{m_1}\oplus\ldots\oplus Z_l^{\oplus m_l}$, and write 
\begin{equation}\label{eqn:StableDecomp}
Z = m_1Z_1\dot{+}\ldots\dot{+}m_lZ_l.
\end{equation}
\end{definition} 
\noindent Any $\text{GL}(\textbf{d})$-invariant, irreducible, closed subvariety $Z$ of
$\text{rep}_Q(I, \textbf{d})$ with $Z^{ss}_{\theta}\neq \emptyset$ has a $\theta$-stable decomposition
by \cite[Proposition 3]{ModDec}. 

The next theorem tells us that when analyzing moduli spaces of a given irreducible component $Z$,
we may assume that a general point of $Z$ is a direct sum of its $\theta$-stable composition factors,
while the multiplicities in the $\theta$-stable decomposition contribute symmetric powers to the overall moduli space.
As a reminder, the $m^{\text{th}}$ symmetric power $S^m(X)$ of a variety $X$ is the quotient of $\prod_{i=1}^m X$ by the action of the permutation group $S_m$.

\begin{theorem}\cite[Theorem 1]{ModDec}\label{Thm:DecModSp}
Let $A=kQ/I$ be a finite-dimensional algebra and let $Z\subseteq \text{rep}_Q(I, \textbf{d})^{ss}_{\theta}$
be a $\text{GL}(\textbf{d})$-invariant, irreducible, closed subvariety.
Let $Z=m_1Z_1\dot{+}\cdots\dot{+}m_rZ_r$ be a $\theta$-stable decomposition of $Z$ where
$Z_i\subseteq \text{rep}_Q(I, \textbf{d}_i), 1\leq i\leq r$, are pairwise distinct $\theta$-stable irreducible components,
and define $\widetilde{Z}=\overline{Z_1^{\oplus m_1}\oplus\cdots \oplus Z_r^{\oplus m_r}}$. 
\begin{enumerate}
    \item[(a)] If $\mathcal{M}(Z)^{ss}_{\theta}$ is an irreducible component of $\mathcal{M}(A, \textbf{d})^{ss}_{\theta}$, then 
    $$\mathcal{M}(\widetilde{Z})^{ss}_{\theta}=\mathcal{M}(Z)^{ss}_{\theta}.$$
    \item[(b)] If $Z_1$ is an orbit closure, then $$\mathcal{M}(\overline{Z_1^{\oplus m_1}\oplus\cdots\oplus Z_r^{\oplus m_r}})^{ss}_{\theta}\simeq\mathcal{M}(\overline{Z_2^{\oplus m_2}\oplus\cdots\oplus Z_r^{\oplus m_r}})^{ss}_{\theta}.$$
    \item[(c)] Assume now that none of the $Z_i$ are orbit closures. Then there is a natural morphism 
    $$\psi: S^{m_1}(\mathcal{M}(Z_1)^{ss}_{\theta})\times \cdots\times S^{m_r}(\mathcal{M}(Z_r)^{ss}_{\theta})\rightarrow \mathcal{M}(\widetilde{Z})^{ss}_{\theta}$$ which is finite and birational. In particular, if $\mathcal{M}(\widetilde{Z})^{ss}_{\theta}$ is normal then $\psi$ is an isomorphism.
\end{enumerate}
\end{theorem}

The irreducible components of the moduli space 
$\mathcal{M}(A, \textbf{d})^{ss}_{\theta}$ are all of the form $\mathcal{M}(Z)^{ss}_{\theta}$
with $Z$ a $\theta$-semistable irreducible component of $\text{rep}_Q(I, \textbf{d})$,
so the theorem takes all irreducible components of $\mathcal{M}(A, \textbf{d})^{ss}_{\theta}$ into account.   

\section{Geometry of Strongly Simply Connected Multicoil Algebras}

We recall that an algebra $A=kQ/I$ is said to be strongly simply connected if $Q$ has no oriented cycles and the first Hochshild cohomology group $H^1(B,B)$ vanishes for every full convex subcategory $B$ of $A$. Here, a full subcategory $B$ is convex if every path in $Q$ with endpoints in $B$ lies entirely in $B$.

 We now introduce multicoil algebras, as well as a few important structural, homological and geometric results that will be essential for the proof of the main theorem, Theorem \ref{thm:coilmod}. The information in this section comes from the following sources \cite{AssSkow, AssSkowTome, PenaSkow96, Skow97, BobSkow02, SimSkow07}. Throughout this section, $\Gamma_A$ will denote the Auslander-Reiten quiver of $A$ and ind $A$ will denote a full subcategory of mod $A$ consisting of one representative of each isomorphism class of indecomposable $A$-modules.

 By a path in ind $A$, we mean a sequence $$M_0\rightarrow M_1\rightarrow \ldots \rightarrow M_t$$ of nonzero isomorphisms. If $t\geq 1$ and $M_0=M_t$, we call such a path a cycle. We do not require the composition of the maps in a path to be nonzero. As indecomposable $A$-module is said to be directing if it does not lie on a cycle in ind $A$.

We begin by introducing a coil, which is a natural generalization of the notion of a stable tube. Coils occur frequently as Auslander-Reiten components of algebras of polynomial growth. For a description of the admissible operations appearing in the following definition, we refer the reader to \cite{AssSkow, AssSkowTome}.

\begin{definition}\cite{AssSkow}
    A translation quiver is called a coil if there exists a sequence of translation quivers $$\Gamma_0, \Gamma_1, \ldots, \Gamma_m=\Gamma$$ such that $\Gamma_0$ is a stable tube and, for each $0\leq 1< m, \Gamma_{i+1}$ is obtained from $\Gamma_i$ by an admissible operation.
\end{definition}

\begin{definition}\cite{AssSkow}
    Let $A$ be an algebra, a component $\Gamma$ of $\Gamma_A$ is said to be a multicoil if $\Gamma$ contains a full subquiver $\Gamma'$ such that:
    \begin{enumerate}
        \item $\Gamma'$ is a finite disjoint union of standard coils. 
        \item every point $\Gamma\setminus \Gamma'$ is directing in $\text{mod }A$. 
    \end{enumerate}
    An algebra $A$ is said to be a multicoil algebra if, for any cycle $$m=M_0\rightarrow \rightarrow M_1\rightarrow \ldots\rightarrow M_t=M$$ in $\text{mod }A$, the indecomposable modules $M_i$ all lie in one multicoil of $\Gamma_A$.
\end{definition}

Roughly speaking, a multicoil consists of a finite number of coils glued together by some directing parts and a multicoil algebra is an algebra $A$ having the property that every cycle in $\text{mod } A$ consists of modules of a coil of a multicoil of $\Gamma_A$. This definition implies that the $M_i$ actually lie in one coil of the multicoil in which they belong. This is a fact that we will make use of frequently throughout this paper.

One of the reasons multicoiled algebras are studied is due to their relation to tame strongly simply connected algebras of polynomial growth. In fact, we have the following characterization:

\begin{theorem}\cite[Theorem 4.1]{Skow97} Let $A$ be a strongly simply connected algebra. Then $A$ has polynomial growth if and only if $A$ is a multicoil algebra. 
\end{theorem}

In general, a multicoil algebra need not be strongly simply connected. One could consider the path algebra of the Kronecker quiver as an example to the contrary. Nevertheless, it follows that we can obtain our main result by understanding moduli of representations of strongly simply connected multicoil algebras. The proposition below is a mix of results from of \cite[\S 4]{Skow97} that we will refer to frequently in later proofs.

\begin{proposition}\cite{Skow97}\label{prop:stdcoil}
    Let $A$ be a strongly simply connected multicoil algebra, then every cycle of nonzero nonisomorphisms in $\text{ind A}$ consists of modules in one standard coil. If $\Gamma$ is such a coil, its support algebra $B=\text{supp}\,\Gamma$ is a full convex subcategory of $A$ and is a tame coil enlargement of a tame concealed algebra.
\end{proposition}

If $\Gamma$ is a such a coil, then with $B=\text{Supp }\, \Gamma$, we have the decomposition $$\text{ind}\,B = \mathcal{P}\vee \mathcal{C} \vee \mathcal{Q},$$ where $\Gamma\subseteq \mathcal{C}, $ there is no path from $\mathcal{C}$ to $\mathcal{P}$, and every object of $\mathcal{P}$ has projective dimension at most $1$.

The main homological property that we will generalize in order to begin proving Theorem \ref{thm:coilmod} is the following. 

\begin{proposition}\cite[Theorem B]{PenaSkow96}\label{prop:indec_smooth}
    Let $A$ be a strongly simply connected multicoil algebra, then $$\text{Ext}^r_A(X,X)=0$$ for any $r\geq 2$ and any indecomposable $A$-module $X$.  
\end{proposition}

By Proposition \ref{prop:smoothness}, the above Proposition allows us to conclude that any such indecomposable $A$-module $X$ is a smooth point of the moduli space. As $M$ is a direct sum of stable modules, the above result does not apply as it may include many terms of the form $\text{Ext}^2_A(S_i, S_j)$ with $S_i\ncong S_j$. Furthermore, we do not know whether the direct summands of the polystable module lie within the same coil, which is a condition in the proof of Proposition \ref{prop:indec_smooth}. 

Throughout this paper, we will be passing between standard coils and their support algebras. To ensure our results remain valid through this transition, we have the following lemma.

\begin{lemma}
Let $B$ be a full convex subcategory of a bound quiver algebra $A$. If $X,Y$ are $B$-modules, regarded as $A$-modules by extension by zero, then $$\text{Ext}^r_B(X,Y)\cong \text{Ext}^r_A(X,Y)\qquad \text{for } r\geq 0$$
\end{lemma}

\begin{proof}
    A proof in the particular context of convex path subalgebras is provided by Theorem 4.2 of \cite{GreenMarcos17}.
\end{proof}

For a coil $\Gamma$ and an indecomposable $X\in \Gamma$, the proof of \cite[Proposition 1.2]{PenaSkow96} gives a projective-cover sequence whose kernel has the form $$0\rightarrow \Omega (X)\rightarrow P(X)\rightarrow X\rightarrow 0,\qquad \Omega (X)=X_1\oplus X_2$$ where $X_1$ is projective and $X_2\in \text{add}\,\mathcal{P}$. As such, $\text{pdim}_B X\leq 2$. The second part of the same proposition makes use of this projective cover sequence to prove $$\text{Ext}^r_B(X,X)=0$$ for $r\geq 2$. We will generalize this argument to a pairwise version in order to prove Lemma \ref{lem:coilvanish}.

\begin{lemma}\label{lem:coilvanish}
    Let $X$ and $Y$ be indecomposable modules lying in the same standard coil of $A$. Then $$\text{Ext}^r_A(X,Y)=0\qquad \text{for every } r\geq 2.$$ 
\end{lemma}
\begin{proof}
    Let $B$ be the support algebra of the coil. We know $B$ is a full convex subcategory of $A$ (see \S 3.1 of \cite{PenaSkow96}), and we may write $\Omega X=X_1\oplus X_2$ where $X_1$ is projective and $X_2\in \text{add}\, \mathcal{P}$. Every indecomposable summand of $X_2$ has projective dimension at most $1$.

    First, we show $$\text{Ext}^1_B(X_2, Y)=0.$$ It suffices to take an indecomposable summand $L$ of $X_2$. If $L$ is projective, we are done, otherwise, suppose $\text{Ext}^1_B(L, Y)\neq 0$. Auslander-Reiten duality then gives a nonzero map $$D\text{Ext}^1_B(L,Y)\cong \overline{\text{Hom}_B(Y,\tau L)}.$$ In conjunction with the almost-split exact sequence $$0\rightarrow \tau L\rightarrow E\rightarrow L\rightarrow 0$$ we have a path from the indecomposable coil module $Y$ to the module $L\in \mathcal{P}$. As $\text{Hom}(\mathcal{C},\mathcal{P})=0$, we have a contradiction and $\text{Ext}^1_B(L,Y)=0$, thus $$\text{Ext}^1_B(X_2,Y)=0.$$ The induced long exact sequence of $$0\rightarrow \Omega (X)\rightarrow P(X)\rightarrow X\rightarrow 0$$ yields $$\text{Ext}^2_B(X,Y)\cong\text{Ext}^1_B(\Omega(X),Y)\cong \text{Ext}^1_B(X_2,Y)=0.$$ Similarly, for $r\geq 3,$ we have $$\text{Ext}^r_B(X,Y)\cong \text{Ext}^{r-1}_B(X_2,Y)=0$$ because $\text{pdim} \,X_2\leq 1$.
\end{proof}

We now move towards showing $\text{Ext}^2_A(S_i, S_j)=0$ for stable $A$-modules $S_i, S_j$. Lemma \ref{lemma:singlecoil} proves the result for stable modules within the same strongly simply connected component, but it alone is not enough to conclude smoothness of the global moduli space. We remind the reader that $Q_{S}$ denotes the $\text{Ext}$-quiver whose vertices are indexed by semi-bricks within the set $\mathcal{S}$. In this particular context, it is helpful to view the semi-bricks as stable modules.

\begin{lemma}\label{lemma:singlecoil}
        Let $\Sigma$ be a strongly simply connected component of $Q_{\mathcal{S}}$ that contains an oriented cycle, then all bricks indexed by $\Sigma$ lie in one standard coil. Consequently, $$\text{Ext}^r_A(S_i, S_j)=0,\qquad \text{for } i,j\in \Sigma, r\geq 2.$$
\end{lemma}
    
\begin{proof}
    Because $\Sigma$ is finite and strongly connected, it has a closed directed walk $$i_0\rightarrow i_1\rightarrow \ldots \rightarrow i_s=i_0$$ that visits every vertex of $\Sigma$. Consider an arrow $i\rightarrow j$ in this walk. By definition, we have $\text{Ext}^1_A(S_i, S_j)\neq 0$, which implies $S_i$ is not projective. Auslander duality provides a nonzero map $$S_j\rightarrow \tau S_i$$ which thus yields a path of nonzero nonisomorphisms $$S_j\rightsquigarrow S_i$$ whenever we have an Ext-arrow $i\rightarrow j$. If the map $S_j\rightarrow \tau S_i$ is an isomorphism, then simply omit the map; the almost-split part still gives the required nontrivial path.

    Applying the above observation to each arrow of $i_0\rightarrow i_1\rightarrow \ldots \rightarrow i_s=i_0$ and concatenating the resulting paths in reverse cyclic order, we obtain a cycle of nonzero nonisomorphisms in $\text{ind}\, A$ passing through every $S_i$ with $i\in \Sigma$. Proposition \ref{prop:stdcoil} then places every module in this cycle within one standard coil. We can then apply Lemma \ref{lem:coilvanish} to conclude $$\text{Ext}^r_A(S_i, S_j)=0,\qquad \text{for } i,j\in \Sigma, r\geq 2.$$
\end{proof}

The next proposition gives a combinatorial description of the oriented cycles within strongly simply connected components of $Q_{\mathcal{S}}$ that served as the environment in Lemma \ref{lemma:singlecoil}. The utility of this lemma will arise in the statement of Lemma \ref{lemma:regularity}. Namely, we will be able to assume an oriented cycle in a strongly connected component is a simple directed cycle of the form $$1\rightarrow 2\rightarrow \ldots\rightarrow r\rightarrow 1.$$

\begin{proposition}\label{prop:oriented_cycle}
    Every strongly connected component of the Ext-quiver $Q_{\mathcal{S}}$ that contains an oriented cycle is a simple directed cycle. Equivalently, every vertex has one incoming arrow and one outgoing arrow, and every arrow has multiplicity one. The one-vertex case is a single loop of multiplicity one.
\end{proposition}
\begin{proof}
    Fix such a component $\Sigma$, relabel its vertices $1,\ldots, t$ and let $E=(e_{ij})$ be its nonnegative adjacency matrix. By Lemma \ref{lemma:singlecoil}, we have $$\text{Ext}^2_A(S_i, S_j)=0 \quad \text{for } 1\leq i,j\leq t.$$ For positive integers $n_1,\ldots, n_t$ we may define $$N=\bigoplus_{i=1}^t S_i^{\oplus n_i}$$ which satisfies $\text{Ext}^2_A(N,N)=0$. By Proposition \ref{prop:smoothness}, We have that $N$ is a smooth point of the representation variety and lies in a unique irreducible component $C_N$.

    Making use of the dimension bound on tame irreducible components and the properties of the Ext-quiver we find 
    \begin{align*}
        \dim \text{GL}(\textbf{d}_N)&\geq \dim C_N\\
        &=\dim \text{GL}(\textbf{d}_N)-\dim \text{End}_A(N)+\dim \text{Ext}^1_A(N,N)\\
        &=\dim\text{GL}(\textbf{d}_N)-\sum_in_i^2+\sum_{i,j} e_{ij}n_in_j 
    \end{align*}
which implies $$\sum_{i}n_i^2-\sum_{i,j}e_{ij}n_in_j\geq 0.$$ We thus have $$n^T(I-E)n\geq 0$$ for every positive integral vector $n$. Homogeneity extends the inequality to rational vectors and continuity to every positive real vector. 

As $\Sigma$ is strongly connected, the adjacency matrix is irreducible. By the Perron-Frobenius theorem, there exists a positive real vector $v$ with $Ev=\rho(E)v$. Substituting into the previous equation, we have $$0\leq v^T(1-E)v=(1-\rho(E))v^tv$$ which implies $\rho(E)\leq 1$. Strong connectively implies every row of $E$ has sum at least $1$. The Collatz-Wielandt inequality simultaneously gives $\rho(E)\geq 1$, thus $$\rho(E)=1.$$ Let $u$ be the left Perron vector, so $u^TE=u^T$. It follows that we have $$u^T(E\textbf{1})=u^T\textbf{1}.$$ Every coordinate of $E\textbf{1}$ as at least one, but is also at most 1, for if even one coordinate where larger than $1$, the positivity of every coordinate of $u$ would force $u^T(E\textbf{1})>u^T\textbf{1}$. Thus every row sum equals $1$. As the entries of $E$ are nonnegative integers, each row contains one entry $1$ and all other entries are $0$. A finite directed graph with one outgoing edge at every vertex is strongly connected only if it is one directed cycle through all vertices. Each vertex then also has one incoming edge, proving the proposition.
\end{proof}

\section{Smoothness of Moduli of Strongly Simply Connected Multicoiled Algebras}

We prove smoothness via one-parameter subgroups. Throughout this section, we assume $k$ is algebraically closed with characteristic $0$ and $A=kQ/I$ is a finite dimensional bound quiver algebra. We write $\text{Rep}_A(\textbf{d})$ for the scheme-theoretic representation space, $\mathcal{M}^{\text{sch}}(A,\textbf{d})^{ss}_{\theta}$ for its GIT quotient with respect to $\theta$ as in King's construction \cite{KING} and the corresponding quotient of the reduced representation variety is written $\mathcal{M}(A,\textbf{d})^{ss}_{\theta}$.

We begin with the following Lemma, which will then be applied to the representation space context in Proposition \ref{prop: invariant_sheaf}.

\begin{lemma}\label{lemma:invariance}
    Let $H$ be a reductive algebraic group acting on an affine scheme $Z$ of finite type over $k$, and let $z\in Z(k)$ be fixed by $H$. Let $\lambda:\mathbb{G}_m\rightarrow Z(H)$ be a central one-parameter subgroup. If every $\lambda$-weight on $T_zZ$ is nonnegative, then restriction induces an $H$-equivariant isomorphism $$(\widehat{\mathcal{O}}_{Z,z})^{\lambda}\cong \widehat{\mathcal{O}}_{Z^{\lambda}, z}.$$ 
    
    \noindent Additionally, if $Z^{\lambda}$ is smooth at $z$, then with $W=T_z(Z^{\lambda})$, $$(\widehat{\mathcal{O}}_{Z,z})^H\cong k[[W^{\vee}]]^H.$$ 
\end{lemma}
\begin{proof}
    We write $B=\widehat{\mathcal{O}}_{Z,z}$ and denote the maximal ideal by $\mathfrak{m}$. As every $\lambda$-weight on $T_zZ$ is nonnegative, it follows the weights on the cotangent space $\mathfrak{m}/\mathfrak{m}^2=(T_zZ)^{\vee}$ are nonpositive. For each $r\geq 0$, multiplication yields a surjection 
    \begin{align*}
        {\text{Sym}}^r(\mathfrak{m}/\mathfrak{m}^2)&\twoheadrightarrow{} \mathfrak{m}^r/\mathfrak{m}^{r+1}\\
        [f_1][f_2]\cdots [f_r]&\mapsto [f_1f_2\cdots f_r]
    \end{align*}
    As multiplication adds weights, every graded piece $\mathfrak{m}^r/\mathfrak{m}^{r+1}$ has only nonpositive weights.

    Now define $B_n=B/\mathfrak{m}^{n+1}$ which is a finite dimensional ring retaining terms through order $n$, which still has nonpositive weights by the exactness of taking weight spaces. Writing $$(B_n)_a=\{b\in B_n\,:\, \lambda(t)\cdot b=t^a\cdot b\} \quad \text{and}\quad  (B_n)_{<0}=\bigoplus_{a<0} (B_n)_a$$
    then it is quickly seen $(B_n)_{<0}$ is an ideal of $B_n$ with $B_n=(B_n)_{0}\oplus (B_n)_{<0}.$ It follows from restriction that we have 
    \begin{equation}\label{eq:grading}
    B^{\lambda}_n=(B_n)_0\xrightarrow{\sim} B_n/(B_n)_{<0}.
    \end{equation}

    For an affine $\mathbb{G}_m$-scheme, the fixed subscheme ideal is generated by all nonzero-weight functions: If $f$ has weight $a\neq 0$, then at a fixed point $p$, we have $$f(p)=(\lambda(t)\cdot f)(p)=t^af(p).$$ Choosing $t$ with $t^a\neq 1$ forces $f(p)=0$. In $B_n$, every nonzero weight is negative. Since the negative-weight subspace is an ideal, it is precisely the fixed subscheme-ideal.

    An element of $B$ is invariant precisely when each $B_n$ is invariant, so it follows $B^{\lambda}=\displaystyle{\varprojlim_n} B_n^{\lambda}$ and applying equation \ref{eq:grading} at every order yields $$(\widehat{\mathcal{O}}_{Z,z})^{\lambda}=B^{\lambda}\cong\widehat{\mathcal{O}}_{Z^{\lambda}, z}.$$

    To prove the second assertion for smooth $Z^{\lambda}$, we first note that if $p$ is fixed by $\lambda$, then centrality gives $$\lambda(t)\cdot (h\cdot p)=h\cdot (\lambda(t)\cdot p)=h\cdot p.$$ Thus $H$ preserves $Z^{\lambda}$, and restriction is $H$-equivariant. Moreover, an $H$-invariant function is $\lambda$-invariant because $\lambda$ takes values in $H$, thus 
    \begin{equation}\label{eq: invariance}
    B^H=(B^{\lambda})^H\cong (\widehat{\mathcal{O}}_{Z^{\lambda},z})^H.
    \end{equation}

    Put $Y=Z^{\lambda}$ and assume it is smooth at $z$, then its completed local ring is a power-series ring in $d=\dim T_zY=\dim W$ parameters. If we let $\mathfrak{n}$ denote the maximal ideal of $z$ in $k[Y]$, then we have $$\mathfrak{n}/\mathfrak{n}^2\cong W^{\vee}.$$ Reductivity allows an $H$-equivariant linear section $$s:W^{\vee}\rightarrow \mathfrak{n}$$ of the quotient map, so each linear coordinate is lifted to an actual function, compatibly with $H$. These lifts then induce a continuous $H$-equivariant map $$k[[W^{\vee}]]\rightarrow \widehat{\mathcal{O}}_{Y,z}$$ which is actually an isomorphism by the smoothness of $Y$, and the fact that the chosen parameters form a basis of its cotangent space. Combining with equation \ref{eq: invariance}, we get $$ k[[W^{\vee}]]^{H}\cong B^H\cong (\widehat{\mathcal{O}}_{Z, z})^H.$$
\end{proof}

\begin{proposition}\label{prop: invariant_sheaf}
    Let $\displaystyle{M=\bigoplus_{i=1}^t S_i^{\oplus m_i}}$ be $\theta$-polystable, with pairwise nonisomorphic $\theta$-stable factors $S_i$, and put $$H=\text{Aut}_A(M)=\prod_i \text{GL}(m_i).$$ Let $\Sigma_1,\ldots, \Sigma_s$ be the strongly simply connected components of the Ext-quiver of the $S_i$. Suppose that $$\text{Ext}^2_A(S_i, S_j)=0$$ whenever $i,j$ belong to the same component containing an oriented cycle. Setting $$M_{\nu}=\bigoplus_{i\in \Sigma_{\nu}} S_i^{\oplus m_i},\qquad W=\bigoplus_{\nu=1}^s \text{Ext}^1_A(M_{\nu}, M_{\nu})$$ then $$k[[W^{\vee}]]^H=\widehat{\mathcal{O}}_{\mathcal{M}^{\text{sch}}(A,\textbf{d})^{ss}_{\theta},[M]}\qquad \text{where}\qquad \textbf{d}=\dim M.$$
\end{proposition}

\begin{proof}
    By definition, two vertices belong to the same strongly simply connected component if there are directed paths from either one component to the other. For our purposes, we collapse each component to a single vertex to get an acyclic graph and then choose pairwaise disjoint positive integers $a_1, a_2, \ldots, a_s$ such that $a_u<a_v$ whenever there is an arrow from $\Sigma_u\rightarrow \Sigma_v$.

    Define $\lambda: \mathbb{G}_m\rightarrow H$ by $$\lambda(t)\mid_{M_\nu}:=t^{a_{\nu}}\text{id}_{M_{\nu}}.$$ As a scalar matrix, it follows $\lambda(\mathbb{G}_m)\subseteq Z(H)$, which is the required centrality property of Lemma \ref{lemma:invariance}. We write $$V=\text{Ext}^1_A(M,M)=\bigoplus_{\mu, \nu}\text{Ext}^1_A(M_{\mu}, M_{\nu}).$$ On a matrix extension from $M_{\mu}$ and $M_{\nu}$, an automorphism acts by simultaneous conjugation, thus $$\lambda(t)\cdot X=t^{a_{\nu}}Xt^{-a_{\mu}}=t^{a_{\nu-\mu}}X.$$ If $\mu=\nu$, this is zero, but if $\mu\neq \nu$ and the extension space is nonzero, then the Ext-quiver has an arrow from $\Sigma_{\mu}$ to $\Sigma_{\nu}$, so the chosen ordering gives $$a_{\nu}-a_{\mu}>0,$$ thus all weights on $V$ are nonnegative and $$V^{\lambda}=\bigoplus_{\nu}\text{Ext}^1_A(M_{\nu}, M_{\nu})=W.$$

    Let $$G=\text{GL}(\textbf{d})=\bigoplus_{v\in Q_0} \text{GL}(d_v),$$ which contains $H$ as the subgroup fixing $M$. Semistability provides a semi-invariant function $f$ with $f(M)\neq 0$, which yields an affine open $$X=\text{Rep}_A(\textbf{d})_f\subseteq \text{Rep}_A(\textbf{d})^{ss}_{\theta}$$ where the subscript $f$ indicates the locus where $f$ is invertible. The definition of semi-stability proves $X$ is $G$-stable. As $M$ is polystable, its $G$-orbit is closed in the semistable locus and therefore in $X$.

    With $$D=\text{Rep}_Q(\textbf{d})=\bigoplus_{\alpha:v\rightarrow w} \text{Hom}_k(k^{d_v}, k^{d_w})$$ we have $T_MD\cong D$ as $D$ is a vector space. The base change action is $$(g\cdot N)_{\alpha}=g_w N_{\alpha} g_v^{-1}.$$ Taking an infinitesimal base change $g_v=I+\epsilon \xi_v$, then $g_v^{-1}=I-\epsilon \xi_v$ which gives the action $$(g\cdot M)_{\alpha}=M_{\alpha}+\epsilon(\xi_wM_{\alpha}-M_{\alpha} \xi_v).$$ We define 
    \begin{align*}
    d_M:\text{Lie}(G)&\rightarrow D\\
    (\xi_v)_v&\mapsto (\xi_wM_{\alpha}-M_{\alpha}\xi_v)_{\alpha}
    \end{align*} 
    which has image $B^1=T_M(G\cdot M)$ and $\ker d_M=\text{End}_A(M)=\text{Lie}(H)$, thus $$\text{Lie}(G)/\text{Lie}(H)\xrightarrow[]{\sim} B^1\qquad\text{and}\qquad T_MX/B^1\xrightarrow[]{\sim} \text{Ext}^1_A(M,M),$$ which is Voigt's lemma.

    As $H$ fixes $M$, it preseves $B^1$ as well. Reductivity gives an $H$-invariant complement $$D=B^1\oplus L.$$ Let $X=\text{Rep}_a(\textbf{d})_f$ be the affine chart. We impose the relations on $Z_0=X\cap (M+L)$, which is taken scheme-theoretically, retaining all defining equations. The tangent space is $$T_MZ_0=T_MX\cap L$$ and as $B^1\subseteq T_MX$, we have $T_MX=B^1\oplus (T_MX\cap L)$; therefore, $$T_MZ_0\cong T_MX/B^1\cong \text{Ext}^1_A(M, M).$$ 

    On $M+L$, the natural group action map is $(g,N)\mapsto (g,N)$, but different pairs describe the same information, for example, with $h\in H$, we have $(gh^{-1})(h\cdot N)=g\cdot N$, therefore we identify $(g,N)\sim (gh^{-1}, h\cdot N)$ and write $G\times^H(M+L)$ for the resulting space and 
    \begin{align*}
        \alpha:G\times^H(M+L)&\rightarrow D\\
        [g,N]&\mapsto g\cdot N
    \end{align*}
    The differential at $[1,M]$ is the isomorphism 
    \begin{align*}
    (\text{Lie } G/\text{Lie } H)\oplus L&\rightarrow D\\
    (\xi, l)&\mapsto \xi\cdot M+l,
    \end{align*} which is therefore etale at $[1,M]$. As the etale property is preserved by base-change, we can perform basechange along $X\rightarrow D$, which shows that $G\times ^HZ_0\rightarrow X$ is etale near $[1,M]$ via the square 
    \begin{figure*}[h]
        \centering
        \includegraphics[scale=.35]{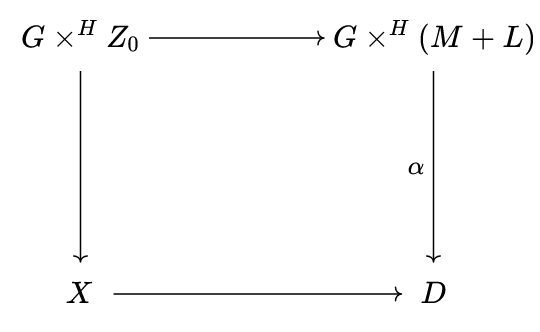}
    \end{figure*}

    At the distinguished point $[1,M]$, as $M$ is fixed by $H$, its $G$-orbit in $G\times ^HZ_0$ is the closed section $G/H$. Further, by the polystability of $M$, $G\cdot M$ is closed in $X$. Lastly, the stabilizers at $[1,M]$ and $M$ are both $H$, and $F:G\times ^H Z_0\rightarrow X$ induces the identity on them. The quotient of $G\times ^HZ_0$ by $G$ is $Z_0//H$, so the fundamental Luna slice lemma gives etale morphism $Z_0//H\rightarrow Z_0//G$ near the point represented by $M$. As $X//G$ is the relevant affine chart of the moduli space $\mathcal{M}^{\text{sch}}(A,\textbf{d})^{ss}_{\theta}$, this yields $$\widehat{\mathcal{O}}_{\mathcal{M}^{\text{sch}}(A,\textbf{d})^{ss}_{\theta},[M]}\cong (\widehat{\mathcal{O}}_{Z_0,M})^H$$ where compatability of completion and invariants is \cite[Proposition 4.13 and Remark 4.17]{AHR20}.

    To apply Lemma \ref{lemma:invariance}, we need to show $Z^{\lambda}$ is smooth at $M$. As the integers $a_{\nu}$ are distinct, a $\lambda$-fixed representation preserves the block decomposition at every vertex, so scheme-theoretically we have $$\text{Rep}_A(\textbf{d})\cong \prod_{\nu=1}^s \text{Rep}_A(\dim M_{\nu}).$$ For a cyclic component, we have $\text{Ext}^2(M_{\nu},M_{\nu})=0$ by hypothesis, thus the corresponding factor is smooth at $M_{\nu}$. A component without an oriented cycle is a single vertex without a loop, so its block satisfies $\text{Ext}^1(M_{\nu},M_{\nu})=0$ and is therefore smooth as well. It follows $Y=X^{\lambda}$ is smooth at $M$.

    Taking fixed subspaces, we have $D^{\lambda}=(B^1)^{\lambda}\oplus L^{\lambda}$ and we let $p:D^{\lambda}\rightarrow (B^1)^{\lambda}$ be the associated projection. Since $(B^1)^{\lambda}\subseteq T_MY$, the map 
    \begin{align*}
    Y&\rightarrow (B^1)^{\lambda}\\
    y&\mapsto p(y-M)
    \end{align*}
    has surjective differential at $M$. Its zero fiber is $Y\cap (M+L^{\lambda})=Z_0^{\lambda}$, so this fiber, and thus $Z^{\lambda}$ is smooth at $M$. Furthermore, $$T_M(Z^{\lambda})=(T_MZ)^{\lambda}=W.$$ 

    At last, we can apply Lemma \ref{lemma:invariance} to $Z$ in conjunction with $$\widehat{\mathcal{O}}_{\mathcal{M}^{\text{sch}}(A,\textbf{d})^{ss}_{\theta},[M]}\cong (\widehat{\mathcal{O}}_{Z_0,M})^H$$ to conclude $$k[[W^{\vee}]]^H=\widehat{\mathcal{O}}_{\mathcal{M}^{\text{sch}}(A,\textbf{d})^{ss}_{\theta},[M]}.$$
\end{proof}

\begin{lemma}\label{lemma:regularity}
Consider the directed cycle $$1\rightarrow 2\rightarrow \ldots\rightarrow r\rightarrow 1$$ with dimension vector $\textbf{m}=(m_1,\ldots, m_r)$, and put $q=\min_i m_i$. Its invariant ring under $\text{GL}(\textbf{m})$ is a polynomial ring in $q$ variables.
\end{lemma}
\begin{proof}
    Write the arrow maps as $$X_i:k^{m_i}\rightarrow k^{m_{i+1}}\quad (1\leq i\leq r), \text{ with } X_r:k^{m_r}\rightarrow k^{m_1}$$ and set $$p=X_rX_{r-1}\ldots X_1\in\text{End}(k^{m_1}).$$ Every oriented closed walk is a power of the basic cycle, possibly with a different starting vertex. Cyclic invariance of trace shows that all its trace functions are among $$\text{tr}(P^n),\quad n\geq 1.$$ Le Bruyn-Procesi therefore says that $\text{tr}(P^n)$ generates the invariant ring \cite[Theorem 1]{LBP90}.

    The map $P$ factors through every $k^{m_i}$ and thus $\text{rank } P\leq q$. Thus its characteristic coefficients $c_j(P)$ vanish for $j>q$. Newton identities, valid in characteristic $0$, show that the traces generate the same algebra as $$c_1(P),\ldots, c_q(P).$$ 
    
    It remains to show that these $q$ functions are algebraically independent. We choose a $q$-dimensional subspace $U_i\subseteq k^{m_i}$ at every vertex. Make every arrow except one an isomorphism $U_i\rightarrow U_{i+1}$, zero on a chosen complement, and make the remaining arrows diagonal on $U_i$, with diagonal entries $t_1,\ldots, t_q$. Then $P$ has eigenvalues $t_1,t_2,\ldots, t_q$ and zeros, so the restrictions of the $c_1(P),\ldots, c_q(P)$ are the elementary symmetric polynomials in the algebraically independent variables $t_1,\ldots, t_q$. They are algebraically independent. Thus the invariant ring is $k[c_1(P),\ldots, c_q(P)]$.
\end{proof}

\begin{theorem}\label{thm:smoothness}
    Let $A$ be a strongly simply connected multicoil algebra. For every dimension vector $\textbf{d}$ and weight $\theta$, the scheme $\mathcal{M}^{\text{sch}}(A,\textbf{d})^{ss}_{\theta}$ is smooth. Specifically, at a point represented by $\displaystyle{M=\bigoplus_i S_i^{\oplus m_i}}, $

$$\widehat{\mathcal{O}}_{\mathcal{M}^{\text{Sch}}(A,\textbf{d})^{ss}_{\theta},[M]}\cong k[[u_1,\ldots, u_r]],\qquad r=\sum_{\Sigma \text{ cyclic}}\min_{i\in \Sigma} m_i.$$
\end{theorem}
\begin{proof}
   The conclusion of Lemma \ref{lemma:singlecoil} provides the $\text{Ext}^2_A$-vanishing required for Proposition \ref{prop: invariant_sheaf} and Proposition \ref{prop:oriented_cycle} proves each cyclic strongly connected component can be identified with a simple oriented cycle. It follows $W$ is the direct sum of the representation spaces of these cycles. Lemma \ref{lemma:regularity} tells us we have a polynomial invariant ring with the indicated number of generators. Completing at the image of the zero representation, using \cite[Remark 4.17]{AHR20}, yields $k[[W^{\vee}]]^H\cong k[[u_1, u_2, \ldots, u_r]]$. Hence the completed local ring is regular at every closed point. As $k$ is perfect and the quotient is of finite type over $k$, it is smooth.
\end{proof}

\begin{remark}
    The same conclusion holds for the quotient of the reduced representation variety. Indeed, on an affice quotient chart, let $C$ be the coordinate ring and $N=\sqrt{(0)}$. Exactness of invariants gives $$(C/N)^G\cong C^G/(N\cap C^G)=(C^G)_{\text{red}}.$$ Theorem \ref{thm:smoothness} shows that the scheme quotient is already reduced; therefore $$\mathcal{M}(A,\textbf{d})^{ss}_{\theta}\cong \mathcal{M}^{\text{sch}}(A,\textbf{d})^{ss}_{\theta}.$$
\end{remark}

\begin{proof}[Proof of Theorem~\ref{thm:coilmod}]  
    Let $Y$ be an irreducible component of $\mathcal{M}(A,\textbf{d})^{ss}_{\theta}$. By the moduli decomposition theorem, Theorem \ref{Thm:DecModSp}, after removing orbit-closure factors, there is a finite birational morphism $$\prod_{j=1}^l\text{Sym}^{n_j}(C_j)\rightarrow Y,$$ where each $C_j$ is a moduli space of a $\theta$-stable irreducible component. Since $A$ is tame, each $C_j$ is a point or a rational projective curve, \cite[Proposition 12]{ChiCar}. Discarding point factors and letting $\nu_j:\mathbb{P}^1\rightarrow C_j$ be the normalization maps, then their symmetric powers give a finite birational morphism $$\prod_{j=1}^{l}\mathbb{P}^{n_j}\cong \prod_{j=1}^l\text{Sym}^{n_j}(\mathbb{P}^1)\rightarrow Y.$$ By Theorem \ref{thm:smoothness}, $Y$ is smooth and hence normal, meaning the above map is an isomorphism. It follows that $Y$ is isomorphic to a product of projective spaces.
\end{proof}
\begin{proof}[Proof of Corollary \ref{cor:pgtssc}]
By Theorem 3.3, every strongly simply connected algebra of polynomial growth is a multicoil algebra. The result thus follows from Theorem \ref{thm:coilmod}.
\end{proof}
 
\bibliographystyle{alpha}
\bibliography{bibliography.bib}

\end{document}